\documentclass[letterpaper,10pt,conference]{ieeeconf}
\IEEEoverridecommandlockouts
\IEEEoverridecommandlockouts                              % This command is only needed if 
\title{\LARGE \bf
Linear-Quadratic-Gaussian Major-Minor Mean Field Games without Perfect Recall
}

\author{Xuanping Zhang$^{1}$, Xiao Zhang$^{2}$ and Wang Yao$^{3}$
\thanks{This work has been submitted to IEEE for possible publication. Copyright may be transferred without notice, after which this version may no longer be accessible.}
\thanks{Corresponding Author: Wang Yao.}
\thanks{*This work was supported by the National Natural Science Foundation of China (NSFC Grant No. 12441101 and 12601852), and the Research Funding of Hangzhou International Innovation Institute of Beihang University (Grant No.2024KQ161)}
\thanks{$^{1}$Xuanping Zhang is with School of Mathematical Sciences and LMIB, Beihang University, Beijing 100191, China; Hangzhou International Innovation Institute of Beihang University, Hangzhou 311115, China (email: {\tt\footnotesize BY2409034@buaa.edu.cn} )}%
\thanks{$^{2}$Xiao Zhang is with School of Mathematical Sciences and LMIB, Beihang University, Beijing 100191, China(email: {\tt\footnotesize xiao.zh@buaa.edu.cn} )}%
\thanks{$^{3}$Wang Yao is with School of Artificial Intelligence and LMIB, Beihang University, Beijing 100191, China(email: {\tt\footnotesize yaowang@buaa.edu.cn} )}%
}
\usepackage{amsmath,amssymb}
\usepackage{mathrsfs}
\newtheorem{theorem}{Theorem}[section]
\newtheorem{lemma}{Lemma}[section]
\newtheorem{remark}{Remark}[section]
\usepackage{graphicx}
\usepackage{epstopdf}
\usepackage{float}

\begin{document}

\maketitle
\thispagestyle{empty}
\pagestyle{empty}

%%%%%%%%%%%%%%%%%%%%%%%%%%%%%%%%%%%%%%%%%%%%%%%%%%%%%%%%%%%%%%%%%%%%%%%%%%%%%%%%
\begin{abstract}

This paper studies a finite-horizon LQG major-minor mean field game without perfect recall (WPR), with exogenous Gaussian private observations. One challenge is that projecting history-based equilibrium controls onto current private observations ensures WPR admissibility but can alter the major state and mean field, invalidating mutual optimality. The other is that unique individual best responses need not yield an equilibrium, since the population strategy affects the major response and hence minor optimization. We eliminate the states to obtain coupled projected operator equations for WPR optimality and mean field consistency. Under strong convexity and a block small-gain condition, we prove equilibrium existence and uniqueness over all square-integrable admissible WPR strategies using Banach's fixed point theorem. Gaussian chaos preservation allows the contraction to exclude higher-order components, establishing affine strategies without an affine ansatz. The limiting controls yield an \(O(N^{-1/2})\)-Nash equilibrium for one major and \(N\) minor agents. Numerical experiments illustrate coupling effects and finite-population approximation.

\end{abstract}

%%%%%%%%%%%%%%%%%%%%%%%%%%%%%%%%%%%%%%%%%%%%%%%%%%%%%%%%%%%%%%%%%%%%%%%%%%%%%%%%
\section{INTRODUCTION}

Mean field game (MFG) theory, developed by Lasry \& Lions in \cite{lasry2006jeux1}, \cite{lasry2006jeux2}, and Huang, Malhamé \& Caines in \cite{huang2006large}, studies differential games with large populations of interacting agents. Each agent's influence on the population vanishes in the limit. Its optimal strategy still depends on population behavior, which must be consistent with the strategies adopted by the population.

Major–minor MFGs (MM MFGs) include a major agent whose influence persists in the population limit \cite{huang2010major}. The state of the major agent affects the strategy of each minor agent, while the minor population affects the major through its aggregate behavior. Zhang et al. \cite{zhang2025nonlinear} study nonlinear MFGs with multiple major agents and multiple populations of minor agents and establish equilibrium existence using Banach's fixed-point theorem.

In MM MFGs with partial observations, decentralized estimation is introduced to the equilibrium analysis. \c{S}en \& Caines \cite{sen2016mean} use nonlinear filtering to construct nonlinear MM MFGs with partial observations of the major agent's state. For LQG MM MFGs with partial observations by all agents, Firoozi \& Caines \cite{firoozi2021partial} apply the separation principle to derive control laws that yield \(\varepsilon\)-Nash equilibria. Both formulations construct controls from estimates based on observation histories.

Using observation histories requires access to past observations. Relaxing this requirement leads to information structures without perfect recall (WPR), which constitutes a nonclassical information structure. The classical LQG control admits affine optimal laws normally. Under nonclassical information, LQG assumptions alone cannot ensure affine optimal strategies, as Witsenhausen's counterexample \cite{witsenhausen1968counterexample} shows. The affine property must be proved within the full admissible WPR strategy space rather than assumed a priori. Charalambous \cite{charalambous2025decentralized} derives decentralized equilibrium conditions for finite-agent stochastic differential games under WPR. For nonlinear MFGs, Zhang et al. \cite{zhang2026partially} study optimality and equilibrium with this information restriction.

In MM MFGs under this information restriction, past controls affect states and the mean field, but decisions use only current private observations. Taking the conditional expectation of a history-based equilibrium control given the current private observation produces an admissible WPR control. However, this projection may alter the population mean control under the common history, changing the major state and mean field, and invalidating mutual optimality. Thus, optimality conditions must be derived directly in the WPR strategy spaces. Consistency identifies the best response of the representative minor agent with the population strategy, which affects the major response and thereby feeds back into minor agent's optimization. Unique individual best responses cannot guarantee equilibrium existence or uniqueness.

In this paper, we study a finite-horizon LQG MM WPR MFG. The private observations are exogenous and Gaussian. State elimination and private projections give individual optimality conditions, which we combine with mean field consistency. A block small-gain condition bounds the gains of population consistency feedback and feedback through the major agent. This gives a weighted-norm contraction and a unique equilibrium. Gaussian chaos preservation \cite{janson1997gaussian} lets the same bound jointly eliminate higher-order components, establishing affinity. The main contributions are as follows:
\begin{itemize}
\item [1)]
We establish an LQG MM WPR MFG model and derive coupled projected operator equations through state elimination. State response operators retain the effects of past controls. We project the first-order conditions onto current private information with the other strategies fixed; imposing consistency under the common history gives a system whose solutions are the equilibria.
\item[2)] 
Under strong convexity and a block small-gain condition, we prove equilibrium existence and uniqueness over all square-integrable admissible WPR strategies using Banach’s fixed point theorem. The weighted-norm contraction bounds population consistency feedback and feedback through the major agent. Since Gaussian chaos orders are preserved, the bound eliminates higher-order components of both strategies; their dependence on current private observations is affine without imposing an affine strategy class.
\item[3)] 
We prove that the limiting equilibrium strategies form an \(\varepsilon_N\)-Nash equilibrium for one major and \(N\) minor agents, with \(\varepsilon_N=O(N^{-1/2})\). Numerical experiments then illustrate the effect of major–minor coupling on expected controls and states, and compare the finite-population empirical mean with the limiting mean field.
\end{itemize}

\section{PROBLEM STATEMENT}

Consider a finite-horizon game on \([0,T]\) with one major agent \(\mathcal P_0\) and \(N\) minor agents \(\mathcal P_i\), \(i=1,\ldots,N\).

The states of agents \(\mathcal P_i\), \(i=0,\ldots,N\), satisfy the following It\^o stochastic differential equations on the complete filtered probability space \((\Omega,\mathcal F,\mathbb F,\mathbb P)\):
\begin{footnotesize}
\begin{equation}
\label{DynamicsNAgent}
\begin{aligned}
dX_t^{0,N}&\!=\!\bigl(A_0X_t^{0,N}\!+\!B_0u_t^0+F_0\bar X_t^N+E_0\Theta_t+b_0\bigr)\,dt\!+\!\Sigma_0\,dW_t^0,\\
dX_t^{i,N}&\!=\!\bigl(AX_t^{i,N}\!+\!Bu_t^i+F\bar X_t^N+GX_t^{0,N}+E\Theta_t+b\bigr)\,dt\!+\!\Sigma\,dW_t^i,
\end{aligned}
\end{equation}
\end{footnotesize}where $\bar X_t^N=\frac1N\sum_{i=1}^NX_t^{i,N},X_0^{0,N}=X_0^0,X_0^{i,N}=X_0^i$.

The common factor and private noise states satisfy
\begin{footnotesize}
\begin{equation}
\label{CommonFactor}
\begin{aligned}
d\Theta_t&=A_{\theta}\Theta_t dt+\Sigma_{\theta} dW_t^{\theta}, \\
dV_t^0&=A_{v 0}V_t^0 dt+\Sigma_{v 0} dB_t^0, \\
dV_t^i&=A_vV_t^i dt+\Sigma_v dB_t^i.
\end{aligned}
\end{equation}
\end{footnotesize}

The private observation processes are
\begin{footnotesize}
\begin{equation}
\label{PrivateObservation}
Y_t^0=c_0+C_0 \Theta_t+D_0V_t^0, \quad Y_t^i=c+C \Theta_t+DV_t^i .
\end{equation}
\end{footnotesize}

At time \(t\), each agent \(\mathcal P_k\) uses only the current observation $\mathcal G_t^k=\sigma\left(Y_t^k\right) \vee \mathcal N, k=0, \ldots, N$, where $\mathcal N$ denotes the family of $\mathbb P$-null sets. The families $(\mathcal G_t^k)_{t\in[0,T]}$ are not necessarily increasing. 

Define the admissible WPR strategy spaces by
\begin{footnotesize}
\begin{equation}
\label{WPRSpace}
\mathcal U_k=\left\{u\!:\! u_t\!=\!\phi_k\left(t, Y_t^k\right)\!,\! \phi_k \text { Borel measurable,} \mathbb E\! \int_0^T\!\left|u_t\right|^2 \!dt<\infty\right\} ,
\end{equation}
\end{footnotesize}and the admissible profiles belong to $\mathcal U^N=\prod_{k=0}^N\mathcal U_k$.

For $\boldsymbol u=(u^0,\ldots,u^N)\in\mathcal U^N$, denote
\begin{footnotesize}
\begin{equation}
\label{TrackingError}
Z_t^{0, N}\!=\!X_t^{0, N}\!-\!H_0 \bar X_t^N\!-\!r_0,\quad 
Z_t^{i, N}\!=\!X_t^{i, N}\!-\!H_1 X_t^{0, N}\!-\!H_2 \bar X_t^N\!-\!r
\end{equation}
\end{footnotesize}as the tracking errors. For the major and minor agents, the quadratic cost functionals are given by
\begin{footnotesize}
\begin{equation}
\label{CostFunctional}
\mathcal J_k(Z, u)\!=\!\frac{1}{2} \mathbb E\!  {\Bigg[\!\int_0^T\!\left(Z_t^{\top}\!Q_k Z_t\!+\!2Z_t^{\top}\!S_ku_t\!+\!u_t^{\top}\! R_ku_t\right) \!dt\Bigg.}  \Bigg.\!+\!Z_T^{\top}\!Q_{k T}Z_T\!\Bigg].
\end{equation}
\end{footnotesize}

For finite population, the costs are
\begin{footnotesize}
\begin{equation}
\label{FiniteCost}
J_0^N(\boldsymbol u)=\mathcal J_0\left(Z^{0, N},u^0\right), \quad J_i^N(\boldsymbol u)=\mathcal J_m\left(Z^{i,N},u^i\right),
\end{equation}
\end{footnotesize}and each agent aims to minimize its expected cost over its admissible strategy space. All coefficient matrices are assumed to have compatible dimensions.

Define the common initial vector by $\chi_0^c
\!:=\!
\begin{pmatrix}
\Theta_0\\
X_0^0\\
V_0^0
\end{pmatrix}
\!\in\!\mathbb R^{d_c}$,where \(d_c\!=\!\dim(\Theta_0)\!+\!\dim(X_0^0)\!+\!\dim(V_0^0)\), and $
\mathcal C_t
\!=\!
\sigma\!\left(
\chi_0^c,W_s^\theta,W_s^0,B_s^0:0\le s\le t
\right)\vee\mathcal N$. The filtration \(\mathcal C\) specifies the common environment for population averages. The information of each agent is determined solely by \(\mathcal G_t^k\).

The representative minor agent is defined through the primitive variables of agent \(1\):
\begin{footnotesize}
\begin{equation}
\label{RepresentativeMinor}
\left(X_0^m,V_0^m,W^m,B^m,Y^m\right):=\left(X_0^1,V_0^1,W^1,B^1,Y^1\right), \quad \mathcal U_m:=\mathcal U_1 .
\end{equation}
\end{footnotesize}

A symmetric population strategy is represented by \(u_t^m=\phi(t,Y_t^m)\), with the same Borel rule \(\phi\) assigned to each minor agent. Its conditional mean under common information is $
\bar u_t=\mathbb E[u_t^m\mid\mathcal C_t]$, interpreted as an element of \(L^2(dt\otimes\mathbb P)\).

As $N \to \infty$, for a major control \(u^0\in\mathcal U_0\) and a population strategy \(u^m\in\mathcal U_m\), the limiting dynamics is
\begin{footnotesize}
\begin{equation}
\label{MFDynamics}
\begin{aligned}
dX_t^0&=(A_0X_t^0+B_0u_t^0+F_0m_t\left.+E_0 \Theta_t+b_0\right) dt+\Sigma_0 dW_t^0,\\
dX_t^v&=(AX_t^v+Bv_t+Fm_t\left.+GX_t^0+E \Theta_t+b\right) dt+\Sigma dW_t^m,
\end{aligned}
\end{equation}
\end{footnotesize}where \(v\in\mathcal U_m\) is the representative minor agent’s control. The initial states are \(X_0^0\) and \(X_0^v=X_0^m\).

The mean field with the population strategy \(u^m\) is 
\begin{footnotesize}
\begin{equation}
\label{MFTerm}
dm_t\!=\!\left((A+F)m_t\!+\!B\bar u_t\!+\!GX_t^0\!+\!E\Theta_t\!+\!b\right) \!dt, m_0\!=\!\mathbb E\left[X_0^m\mid\mathcal C_0\right].
\end{equation}
\end{footnotesize}Under the assumptions below, the next section establishes the conditional mean field consistency 
\begin{footnotesize}
\begin{equation}
\label{MFConsistency}
m_t=\mathbb E[X_t^{u^m}\mid\mathcal C_t].
\end{equation}
\end{footnotesize}

The costs for limiting system are defined through the functionals in \eqref{CostFunctional}:
\begin{footnotesize}
\begin{equation}
\label{MFCost}
J_0(u^0;u^m)=\mathcal J_0(Z^0,u^0),
\qquad
J_m(v;u^0,u^m)=\mathcal J_m(Z^v,v),
\end{equation}
\end{footnotesize}where
\begin{footnotesize}
\begin{equation}
\label{MFErrors}
Z_t^0=X_t^0-H_0m_t-r_0,
\qquad
Z_t^v=X_t^v-H_1X_t^0-H_2m_t-r.
\end{equation}
\end{footnotesize}

Before the formal derivation, several assumptions are necessary to be given.
\begin{itemize}
\item[(a)]All matrix-valued and vector-valued coefficient functions in the dynamics, observations, and costs are deterministic, bounded, and Borel measurable on \([0,T]\).
\item[(b)]For \(k\in\{0,m\}\), the matrices \(Q_k(t)\) and \(R_k(t)\) are symmetric. The terminal cost matrices satisfy \(Q_{kT}\succeq0\). There exist constants \(\lambda_k>0\), such that
\begin{footnotesize}
\begin{equation}
\label{Convex}
\left(\begin{array}{cc}
Q_{k}(t) & S_{k}(t) \\
S_{k}(t)^{\top} & R_{k}(t)
\end{array}\right) \succeq\left(\begin{array}{cc}
0 & 0 \\
0 & \lambda_{k} I
\end{array}\right)
\end{equation}
\end{footnotesize}for a.e. \(t\in[0,T]\).
\item[(c)]The basis $(\Omega,\mathcal F,\mathbb F,\mathbb P)$ satisfies the usual conditions. The processes $W^\theta,W^0,B^0,
(W^i,B^i)_{i\ge1}$ are mutually independent \(\mathbb F\)-Brownian motions. The initial family $\chi_0^c,(X_0^i,V_0^i)_{i \ge 1}$ is \(\mathcal F_0\)-measurable, jointly Gaussian, and independent of all Brownian motions, satisfying $\mathbb E\!\left[
|\chi_0^c|^2+|X_0^1|^2+|V_0^1|^2
\right]<\infty$.
\item[(d)]Conditional on \(\chi_0^c\), the minor initial pairs \((X_0^i,V_0^i)\), \(i\ge1\), are independent and identically distributed.

\end{itemize}

\section{MEAN FIELD FORMULATION VIA CONDITIONAL PROJECTIONS}

The WPR information families may not be increasing. For \(k\in\{0,m\}\), define \(\mathcal H_k=L^2([0,T]\times\Omega,dt\otimes\mathbb P;\mathbb R^{d_{u,k}})\), where \(d_{u,k}\) is the control dimension. Denote $W^c=(W^\theta,W^0,B^0)$, then $ R_t^c=\bigl(\chi_0^c,W^c_{\cdot\wedge t}\bigr), \mathcal C_t=\sigma(R_t^c)\vee\mathcal N $. Set \(\bar{\mathbb P}=(dt/T)\otimes\mathbb P\). Let \(\mathscr I_k\) and \(\mathscr I_{\mathcal C}\) be the \(\bar{\mathbb P}\)-completions of the \(\sigma\)-fields generated by \((t,Y_t^k)\) and \((t,R_t^c)\). For finite-dimensional square-integrable processes, define componentwise

\begin{footnotesize}
\begin{equation}
\label{ConditionalOp}
P_{k} z=\mathbb{E}_{\overline{\mathbb{P}}}\left[z \mid \mathscr{I}_{k}\right], \quad P^{\mathcal{C}} z=\mathbb{E}_{\overline{\mathbb{P}}}\left[z \mid \mathscr{I}_{\mathcal{C}}\right] .
\end{equation}
\end{footnotesize}

\begin{lemma}\label{Projections}
Under Assumptions~(a)--(d), both operators \eqref{ConditionalOp} are orthogonal projections. For every finite-dimensional \(z\in L^2(dt\otimes\mathbb P)\), the following equations hold:
\begin{footnotesize}
\begin{equation}
\label{ControlConsistency}
\begin{aligned}
&\left(P_{k} z\right)_{t}=\phi_{k, z}\left(t, Y_{t}^{k}\right)=\mathbb{E}\left[z_{t} \mid \mathcal{G}_{t}^{k}\right], \\
&\left(P^{\mathcal{C}} z\right)_{t}=\phi_{\mathcal{C}, z}\left(t, R_{t}^{c}\right)=\mathbb{E}\left[z_{t} \mid \mathcal{C}_{t}\right]    
\end{aligned}
\end{equation}
\end{footnotesize}for a.e. \(t\), \(\mathbb P\)-almost surely. Furthermore, \(\mathcal U_k=\operatorname{Ran}P_k\) in \(\mathcal H_k\), and the bounded Borel rules are dense in \(\mathcal U_k\). There exist jointly measurable functions \(\Gamma_k(s,t,\omega)\) and \(\Gamma_{\mathcal C}(s,t,\omega)\) such that $\Gamma_k(s,t,\cdot)=\mathbb E[z_s\mid Y_t^k], \Gamma_{\mathcal C}(s,t,\cdot)=\mathbb E[z_s\mid\mathcal C_t]$, \(\mathbb P\)-a.s. for \(ds\,dt\)-a.e. \((s,t)\).
\end{lemma}

\begin{proof}
Continuous driving paths and Borel coefficients ensure joint measurability of \(Y^k\) and \(R^c\). Choose \(q=P_kz\) measurable before completion. The Doob–Dynkin lemma gives \(q_t=\phi(t,Y_t^k)\) for a Borel function \(\phi\). By the defining property of conditional expectation,
\begin{footnotesize}
\begin{equation}
\label{DefConEx}
\int_{A} \mathbb{E}\left[\left(z_{t}-q_{t}\right) \mathbf{1}_{\left\{Y_{t}^{k} \in B\right\}}\right] d t=0
\end{equation}
\end{footnotesize}for all Borel sets \(A\subseteq[0,T]\) and \(B\) in the observation space. To establish the first identity in \eqref{ControlConsistency}, vary \(A\) in \eqref{DefConEx} and apply the monotone class theorem with a countable generating \(\pi\)-system. The same argument with \(R^c\) proves the second.

The definition \eqref{ConditionalOp} gives \(P_k^2=P_k=P_k^*\), and similarly for \(P^{\mathcal C}\). For \(z\in\mathcal H_k\), Borel factorization gives \((P_kz)_t=\phi(t,Y_t^k)\), so \(P_kz\in\mathcal U_k\) by \eqref{WPRSpace} and square integrability. Conversely, \(u\in\mathcal U_k\) satisfies \(P_ku=u\). Hence \(\operatorname{Ran}P_k=\mathcal U_k\), which is closed since \(P_k\) is a bounded projection. For truncation \(\phi^{(M)}\) to \([-M,M]\), the dominated convergence theorem gives \(\|\phi^{(M)}(t,Y_t^k)-q_t\|_{\mathcal H_k}\to0\), proving density of bounded Borel rules.

For the cross-time result, repeat the construction for \(Z(s,t,\omega)=z_s(\omega)\) on \([0,T]^2\times\Omega\), conditioning on \((s,t,Y_t^k)\) and \((s,t,R_t^c)\). This gives jointly measurable versions with the stated almost-everywhere equalities.
\end{proof}

The observation processes in \eqref{CommonFactor}--\eqref{PrivateObservation} are exogenous, so the projections remain fixed when controls vary. By \eqref{ControlConsistency}, the population average satisfies \(\bar u=P^{\mathcal C}u^m\). Here \(P_k\) restricts controls to current private observations, while \(P^{\mathcal C}\) forms averages under the common history.

\begin{lemma}\label{Consistency}
For any \((u^0,u^m)\in\mathcal U_0\times\mathcal U_m\), the unique square-integrable solution to \eqref{MFDynamics}--\eqref{MFTerm}, with \(v=u^m\), satisfies \eqref{MFConsistency} in \(L^2(\Omega)\) for every fixed \(t\in[0,T]\). A jointly measurable version of \(\mathbb E[X_t^{u^m}\mid\mathcal C_t]\) agrees with \(m\) in \(L^2(dt\otimes\mathbb P)\).
\end{lemma}

\begin{proof}
Lemma~\ref{Projections} and \eqref{CommonFactor}--\eqref{PrivateObservation} give \(\mathcal C\)-progressively measurable versions of \(u^0\) and \(\bar u\). Hence \eqref{MFDynamics}--\eqref{MFTerm} imply that \((X^0,m)\) is \(\mathcal C\)-adapted. Fix \(t\in[0,T]\). For \(s\le t\), the common Brownian increments generating \(\mathcal C_t\) over \(\mathcal C_s\) are independent of \(\mathcal F_s\) by Assumption~(c). Since \(u_s^m\) is \(\mathcal F_s\)-measurable, \(\mathbb E[u_s^m\mid\mathcal C_t] =\mathbb E[u_s^m\mid\mathcal C_s]=\bar u_s\) for a.e. \(s\in[0,t]\). The same independence and the initial condition in \eqref{MFTerm} give \(\mathbb E[X_0^m\mid\mathcal C_t]=m_0\).

Denote \(\Delta_s=X_s^{u^m}-m_s\). Subtracting \eqref{MFTerm} from the minor dynamics in \eqref{MFDynamics} with \(v=u^m\) gives:
\begin{footnotesize}
\begin{equation}
\label{Xs-ms}
d\Delta_s=\bigl(A(s)\Delta_s+B(s)(u_s^m-\bar u_s)\bigr)\,ds+\Sigma(s)\,dW_s^m.
\end{equation}
\end{footnotesize}

Let \(\Phi_A(t,s)\) be the fundamental solution matrix of \(\dot x=A(t)x\), with \(\Phi_A(s,s)=I\). Equation \eqref{Xs-ms} gives:
\begin{footnotesize}
\begin{equation}
\label{DeltaIntegral}
\begin{aligned}
\Delta_t={}&\Phi_A(t,0)(X_0^m-m_0)+\int_0^t\Phi_A(t,s)B(s)(u_s^m-\bar u_s)\,ds\\
+&\int_0^t\Phi_A(t,s)\Sigma(s)\,dW_s^m.
\end{aligned}
\end{equation}
\end{footnotesize}The stochastic integral has zero conditional mean, since \(\Phi_A(t,s)\Sigma(s)\) is deterministic and \(W^m\) is independent of \(\mathcal C_t\). Using the preceding identities for \(X_0^m\) and \(u_s^m\), conditional Fubini applied to \eqref{DeltaIntegral} yields \(\mathbb E[\Delta_t\mid\mathcal C_t]=0\). Since \(m_t\) is \(\mathcal C_t\)-measurable, \eqref{MFConsistency} follows in \(L^2(\Omega)\) for each fixed \(t\). Since \(m\) has continuous paths, the fixed-time identity shows that \(m\) is a jointly measurable version of these conditional means. Lemma~\ref{Projections} gives \((P^{\mathcal C}X^{u^m})_t =\mathbb E[X_t^{u^m}\mid\mathcal C_t]=m_t\) almost surely for a.e.~\(t\). Since both processes are jointly measurable, Tonelli's theorem gives
\begin{footnotesize}
\[
\|P^{\mathcal C}X^{u^m}-m\|_{L^2(dt\otimes\mathbb P)}^2
=\int_0^T\mathbb E|(P^{\mathcal C}X^{u^m})_t-m_t|^2dt=0.
\]
\end{footnotesize}Hence \(P^{\mathcal C}X^{u^m}=m\) in
\(L^2(dt\otimes\mathbb P)\).
\end{proof}

\section{EXISTENCE \& UNIQUENESS OF LQG MM WPR MFG EQUILIBRIUM}

In this section, we retain the effects of past controls through state elimination and project the resulting optimality conditions onto the WPR spaces. Mean field consistency closes the operator system. Under strong convexity and a block small-gain condition, a weighted-norm contraction establishes a unique equilibrium. We prove equilibrium affinity by applying the contraction separately to the preserved Gaussian chaos components.

\subsection{WPR Projected Optimality}

In \(J_0(\cdot;u^m)\), the population strategy and its conditional mean \(\bar u\) remain fixed, while \((X^0,m)\) responds to the major control. In \(J_m(\cdot;u^0,u^m)\), both \(u^0\) and \(u^m\) are fixed. The representative minor agent therefore varies its control in a fixed environment.

Set
\begin{footnotesize}
\begin{equation}
\label{JointResponseMatrices}
\mathbb A(t)=
\begin{pmatrix}
A_0(t)&F_0(t)\\
G(t)&A(t)+F(t)
\end{pmatrix},
\qquad
\mathbb B_0(t)=
\begin{pmatrix}
B_0(t)\\0
\end{pmatrix},
\end{equation}
\end{footnotesize}and \(\mathbb D_0(t)=[I,-H_0(t)]\). Let \(\Phi_{\mathbb A}(t,s)\) denote the fundamental solution matrix associated with \(\mathbb A\). 

For \(k\in\{0,m\}\), let \(w\in\mathcal U_k\) be a control and \(h\in\mathcal U_k\) a control increment. Keep the other strategies, initial states, and driving noises fixed. Writing \(Z^k(w)\) for the corresponding tracking error, with \(Z^m(w)=Z^w\), we define the response operator by $\left(\mathcal{L}_{k} h\right)_{t}=Z_{t}^{k}(w+h)-Z_{t}^{k}(w) $. Let \(\delta\) denote the difference between the two resulting systems. A major deviation changes both \(X^0\) and \(m\), while a minor deviation keeps the environment fixed. Subtracting the corresponding equations in \eqref{MFDynamics}-\eqref{MFTerm} gives:
\begin{footnotesize}
\begin{equation}
\label{DeltaDynamics}
\begin{aligned}
d\binom{\delta X_{t}^{0}}{\delta m_{t}} & =\left[\mathbb{A}(t)\binom{\delta X_{t}^{0}}{\delta m_{t}}+\mathbb{B}_{0}(t) h_{t}\right] dt, \\
d \delta X_{t}^{v} & =\left(A(t) \delta X_{t}^{v}+B(t) h_{t}\right) dt,
\end{aligned}
\end{equation}
\end{footnotesize}with zero initial increments. By \eqref{MFErrors}, the tracking error increments are \(\delta Z_t^0=\delta X_t^0-H_0(t)\delta m_t\) and \(\delta Z_t^m=\delta X_t^v\). Using the fundamental solution matrices \(\Phi_{\mathbb A}\) and \(\Phi_A\), the following equations hold:
\begin{footnotesize}
\begin{equation}
\label{UnilateralResponses}
\begin{aligned}
(\mathcal L_0h)_t
&=\mathbb D_0(t)\int_0^t
\Phi_{\mathbb A}(t,s)\mathbb B_0(s)h_s\,ds,\\
(\mathcal L_mh)_t
&=\int_0^t\Phi_A(t,s)B(s)h_s\,ds.
\end{aligned}
\end{equation}
\end{footnotesize}These expressions are linear in \(h\) and independent of the baseline control \(w\). Define the terminal response \(\mathcal L_{kT}h\) by the corresponding formula at \(t=T\).

Denote \(\mathcal Z_k\!=\!L^2(dt\otimes\mathbb P;\mathbb R^{d_k})\) and \(\mathcal Z_{kT}\!=\!L^2(\Omega;\mathbb R^{d_k})\) with \(d_k\!=\!\dim(Z^k)\). The bounded coefficients and finite horizon ensure that \(\mathcal L_k:\mathcal H_k\to\mathcal Z_k\) and \(\mathcal L_{kT}:\mathcal H_k\to\mathcal Z_{kT}\) are bounded. Linearity yields:
\begin{footnotesize}
\begin{equation}
\label{StateElimination}
Z^k(w)=\zeta_k+\mathcal L_kw, \qquad Z_T^k(w)=\zeta_{kT}+\mathcal L_{kT}w,
\end{equation}
\end{footnotesize}where \(\zeta_k\) and \(\zeta_{kT}\) are the tracking errors at \(w=0\), with the other strategies fixed. Keeping those fixed arguments in \eqref{MFCost}, substitution into \eqref{CostFunctional} gives:
\begin{footnotesize}
\begin{equation}
\label{ReducedCost}
J_k(w)=\tfrac12\langle w,\mathcal K_kw\rangle_{\mathcal H_k}+\langle g_k,w\rangle_{\mathcal H_k}+J_k(0),
\end{equation}
\end{footnotesize}where
\begin{footnotesize}
\begin{equation}
\label{ReducedOperators}
\begin{aligned}
\mathcal K_k={}&R_k+\mathcal L_k^*Q_k\mathcal L_k +\mathcal L_k^*S_k+S_k^*\mathcal L_k+\mathcal L_{kT}^*Q_{kT}\mathcal L_{kT},\\
g_k={}&(\mathcal L_k^*Q_k+S_k^*)\zeta_k +\mathcal L_{kT}^*Q_{kT}\zeta_{kT}.
\end{aligned}
\end{equation}
\end{footnotesize}Here \(g_k\in\mathcal H_k\), coefficient matrices act by pointwise multiplication, and \(S_k^*\) denotes multiplication by \(S_k^\top\).

\begin{lemma}
\label{ProjectedOptimality}
Under Assumptions~(a)--(d), \(\mathcal K_k\) is bounded and self-adjoint, with
\begin{footnotesize}
\begin{equation}
\label{ReducedCoercivity}
\langle h,\mathcal K_kh\rangle_{\mathcal H_k} \ge\lambda_k\|h\|_{\mathcal H_k}^2, \qquad h\in\mathcal U_k.
\end{equation}
\end{footnotesize}Then, for each agent \(\mathcal P_k\), the fixed-strategy problem has a unique best response \(u_k^*\in\mathcal U_k\) satisfying
\begin{footnotesize}
\begin{equation}
\label{ProjectedFOC}
P_k(\mathcal K_ku_k^*+g_k)=0.
\end{equation}
\end{footnotesize}
\end{lemma}

\begin{proof}
Boundedness and self-adjointness follow from \eqref{ReducedOperators}. Applying \eqref{Convex} to \(((\mathcal L_kh)_t,h_t)\) and using \(Q_{kT}\succeq0\) in \eqref{ReducedOperators} yields \eqref{ReducedCoercivity}.

By Lemma~\ref{Projections}, \(\mathcal U_k\) is a closed Hilbert subspace. The Lax--Milgram theorem gives a unique \(u_k^*\in\mathcal U_k\) satisfying \(\langle v,\mathcal K_ku_k^*+g_k\rangle_{\mathcal H_k}=0\) for every \(v\in\mathcal U_k\). Since \(P_k\) is the orthogonal projection onto \(\mathcal U_k\), this is equivalent to \eqref{ProjectedFOC}. For any \(h\in\mathcal U_k\), \eqref{ReducedCost} therefore yields:
\begin{footnotesize}
\begin{equation}
\label{BestResponseGap}
J_k(u_k^*+h)-J_k(u_k^*) =\tfrac12\langle h,\mathcal K_kh\rangle_{\mathcal H_k}\ge\tfrac{\lambda_k}{2}\|h\|_{\mathcal H_k}^2.
\end{equation}
\end{footnotesize}Hence \(u_k^*\) is the unique best response, characterized directly in the WPR space by \eqref{ProjectedFOC}. The projection acts directly on the cost gradient, rather than on a history-based equilibrium control.
\end{proof}

\subsection{Existence \& Uniqueness of Solutions to LQG MM WPR MFG}

Using the matrices in \eqref{JointResponseMatrices}, define the joint state response operators
\begin{footnotesize}
\begin{equation}
\label{JointStateResponses}
\begin{aligned}
(\mathcal S_0u^0)_t
&=\int_0^t\Phi_{\mathbb A}(t,s)\mathbb B_0(s)u_s^0\,ds,\\
(\mathcal S_mu^m)_t
&=\int_0^t\Phi_{\mathbb A}(t,s)\mathbb B_m(s)
  (P^{\mathcal C}u^m)_s\,ds,
\end{aligned}
\end{equation}
\end{footnotesize}where \(S=(X^0,m)^\top\) and \(\mathbb B_m(t)=\binom{0}{B(t)}\). Equations \eqref{MFDynamics}--\eqref{MFTerm} give:
\begin{footnotesize}
\begin{equation}
\label{JointStateDecomposition}
S=S^g+\mathcal S_0u^0+\mathcal S_mu^m,
\end{equation}
\end{footnotesize}where \(S^g\) is the joint state corresponding to \(u^0=u^m=0\).

Define
\begin{footnotesize}
\begin{equation}
\label{CouplingResponses}
\begin{aligned}
(\mathcal E_mz)_t&=\int_0^t\Phi_A(t,s)[G(s),F(s)]z_s\,ds-[H_1(t),H_2(t)]z_t,\\
\mathcal R_{0m}&=\mathbb D_0\mathcal S_m,\qquad
\mathcal R_{m0}=\mathcal E_m\mathcal S_0,\qquad
\mathcal R_{mm}=\mathcal E_m\mathcal S_m.
\end{aligned}
\end{equation}
\end{footnotesize}Combining \eqref{MFErrors}, \eqref{UnilateralResponses}, and \eqref{JointStateDecomposition} gives:
\begin{footnotesize}
\begin{equation}
\label{CoupledErrorDecomposition}
\begin{aligned}
Z^0&=z_0^g+\mathcal L_0u^0+\mathcal R_{0m}u^m,\\
Z^v&=z_m^g+\mathcal L_mv+\mathcal R_{m0}u^0+\mathcal R_{mm}u^m.
\end{aligned}
\end{equation}
\end{footnotesize}The terms \(z_0^g\) and \(z_m^g\) are given by
\begin{footnotesize}
\begin{equation}
\label{BaselineTrackingErrors}
\begin{aligned}
z_{0,t}^g&=\mathbb D_0(t)S_t^g-r_0(t),\\
z_{m,t}^g&=[-H_1(t),I-H_2(t)]S_t^g-r(t)+\Phi_A(t,0)(X_0^m-m_0)\\
&+\int_0^t\Phi_A(t,s)\Sigma(s)\,dW_s^m.
\end{aligned}
\end{equation}
\end{footnotesize}The zero-control joint state \(S^g\) satisfies
\begin{footnotesize}
\begin{equation}
\label{BaselineJointState}
\begin{aligned}
S_t^g&=\Phi_{\mathbb A}(t,0)
\begin{pmatrix}
X_0^0\\m_0
\end{pmatrix}+\int_0^t\Phi_{\mathbb A}(t,s)
\begin{pmatrix}
E_0(s)\Theta_s+b_0(s)\\
E(s)\Theta_s+b(s)
\end{pmatrix}\,ds\\
&+\int_0^t\Phi_{\mathbb A}(t,s)
\begin{pmatrix}
\Sigma_0(s)\\0
\end{pmatrix}\,dW_s^0.
\end{aligned}
\end{equation}
\end{footnotesize}The terminal quantities \(z_{kT}^g\) are obtained by setting \(t=T\) in \eqref{BaselineTrackingErrors}. For \(\ell\in\{0,m\}\), define the terminal response operator by \(\mathcal S_{\ell,T}u=(\mathcal S_\ell u)_T\). The terminal coupling operators are
\begin{footnotesize}
\begin{equation}
\label{TerminalCouplingResponses}
\begin{aligned}
\mathcal R_{0m,T}&=\mathbb D_0(T)\mathcal S_{m,T},\\
\mathcal R_{m\ell,T}u&=\int_0^T\Phi_A(T,s)[G(s),F(s)](\mathcal S_\ell u)_s\,ds\\
&-[H_1(T),H_2(T)]\mathcal S_{\ell,T}u,
\qquad \ell\in\{0,m\}.
\end{aligned}
\end{equation}
\end{footnotesize}Thus the terminal errors have the same decomposition as \eqref{CoupledErrorDecomposition}, with the corresponding terminal operators and \(z_{kT}^g\). All response operators are bounded. \(z_k^g\) and its terminal values are jointly Gaussian with \(Y^k\).

For \((k,\ell)\in\{(0,m),(m,0),(m,m)\}\), define
\begin{footnotesize}
\begin{equation}
\label{CouplingOperators}
\begin{aligned}
\mathcal A_k&=P_k\mathcal K_k|_{\mathcal U_k},\\
\mathcal D_{k\ell}&=P_k\Bigl[(\mathcal L_k^*Q_k+S_k^*)\mathcal R_{k\ell}+\mathcal L_{kT}^*Q_{kT}\mathcal R_{k\ell,T}\Bigr],\\
b_k^g&=P_k\Bigl[(\mathcal L_k^*Q_k+S_k^*)z_k^g+\mathcal L_{kT}^*Q_{kT}z_{kT}^g\Bigr],
\end{aligned}
\end{equation}
\end{footnotesize}where \(\mathcal D_{k\ell}:\mathcal U_\ell\to\mathcal U_k\) and \(b_k^g\in\mathcal U_k\). Using \eqref{ReducedOperators}, substitute \eqref{CoupledErrorDecomposition} and its terminal counterpart into \eqref{ProjectedFOC}. The minor agent's optimality condition is derived with \(u^m\) fixed. Imposing \(v=u^m\) then gives:
\begin{footnotesize}
\begin{equation}
\label{CoupledEquilibrium}
\begin{aligned}
\mathcal A_0u^0+\mathcal D_{0m}u^m+b_0^g&=0,\\
\mathcal A_mu^m+\mathcal D_{m0}u^0+\mathcal D_{mm}u^m+b_m^g&=0.
\end{aligned}
\end{equation}
\end{footnotesize}By Lemmas~\ref{Consistency} and~\ref{ProjectedOptimality}, solutions to \eqref{CoupledEquilibrium} are the limiting equilibria. Unique best responses for fixed strategies of the other agents cannot ensure a common fixed point. The theorem below proves existence and uniqueness for \eqref{CoupledEquilibrium} under a block small-gain condition.

\begin{theorem}
\label{EquilibriumCharacterization}
Suppose Assumptions~(a)--(d) hold. Set \(d_{k\ell}=\|\mathcal D_{k\ell}\|_{\mathcal U_\ell\to\mathcal U_k}\) and define
\begin{footnotesize}
\begin{equation}
\label{SmallGainMatrix}
M=
\begin{pmatrix}
0&d_{0m}/\lambda_0\\
d_{m0}/\lambda_m&d_{mm}/\lambda_m
\end{pmatrix}.
\end{equation}
\end{footnotesize}If
\begin{footnotesize}
\begin{equation}
\label{SmallGainCondition}
\rho(M)<1 \quad\Longleftrightarrow\quad \frac{d_{mm}}{\lambda_m}+\frac{d_{0m}d_{m0}}{\lambda_0\lambda_m}<1,
\end{equation}
\end{footnotesize}then \eqref{CoupledEquilibrium} has a unique solution in \(\mathcal U_0\times\mathcal U_m\). This equilibrium is affine in the private observations:
\begin{footnotesize}
\begin{equation}
\label{AffineEquilibrium}
u_t^{k,*}=a_k(t)+K_k(t)\bigl(Y_t^k-\mathbb E[Y_t^k]\bigr), \quad k\in\{0,m\},
\end{equation}
\end{footnotesize}\(dt\otimes\mathbb P\)-almost everywhere.
\end{theorem}

\begin{proof}
Lemma~\ref{ProjectedOptimality} and \eqref{ReducedCoercivity} give \(\|\mathcal A_k^{-1}\|\le\lambda_k^{-1}\). Hence \eqref{CoupledEquilibrium} is equivalent to \(u=\mathfrak T(u)\), where
\begin{footnotesize}
\begin{equation}
\label{EquilibriumFixedPoint}
\begin{aligned}
\mathfrak T_0(u)&=-\mathcal A_0^{-1}(\mathcal D_{0m}u^m+b_0^g),\\
\mathfrak T_m(u)&=-\mathcal A_m^{-1}\bigl(\mathcal D_{m0}u^0+\mathcal D_{mm}u^m+b_m^g\bigr).
\end{aligned}
\end{equation}
\end{footnotesize}For two inputs \(u\) and \(\widetilde u\), denote \(\delta u=u-\widetilde u\) and \(\delta\mathfrak T=\mathfrak T(u)-\mathfrak T(\widetilde u)\). \eqref{SmallGainMatrix} and \eqref{EquilibriumFixedPoint} give:
\begin{footnotesize}
\begin{equation}
\label{BlockContraction}
\begin{pmatrix}
\|\delta\mathfrak T_0\|_{\mathcal H_0}\\
\|\delta\mathfrak T_m\|_{\mathcal H_m}
\end{pmatrix}
\le M
\begin{pmatrix}
\|\delta u^0\|_{\mathcal H_0}\\
\|\delta u^m\|_{\mathcal H_m}
\end{pmatrix}.
\end{equation}
\end{footnotesize}Choose \(q\in(\rho(M),1)\) and set \(p=(I-M/q)^{-1}\mathbf 1\), where
\(\mathbf 1=(1,1)^\top\). The Neumann series gives \(p\ge\mathbf 1>0\), while \(Mp=q(p-\mathbf 1)<qp\). Hence \eqref{BlockContraction}, in the equivalent norm \(\|u\|_p=\max_{k\in\{0,m\}}\|u^k\|_{\mathcal H_k}/p_k\), yields \(\|\delta\mathfrak T\|_p\le q\|\delta u\|_p\). Banach’s fixed point theorem gives a unique solution to \eqref{EquilibriumFixedPoint}, which is the unique equilibrium by Lemmas~\ref{ProjectedOptimality} and~\ref{Consistency}.

Let \(\mathfrak G\) be the Gaussian Hilbert space generated by the centered initial states and Brownian motions. Denote the orthogonal projection from \(L^2(\Omega)\) onto its \(n\)th Wiener chaos by \(\pi_n\), and set \(\Pi_n=I_{L^2(0,T)}\otimes\pi_n\), acting componentwise. For each fixed \(t\), both \(\sigma(Y_t^k)\) and \(\mathcal C_t\) are generated by closed Gaussian subspaces of \(\mathfrak G\). Conditional expectation onto such a \(\sigma\)-field preserves each Wiener chaos \cite[Thm.~9.3 and Cor.~9.4]{janson1997gaussian}. Lemma~\ref{Projections} and Fubini's theorem therefore give:
\begin{footnotesize}
\begin{equation}
\label{ChaosCommutation}
\begin{aligned}
P_k\Pi_n&=\Pi_nP_k,
&P^{\mathcal C}\Pi_n&=\Pi_nP^{\mathcal C},\\
\Pi_nu^k&\in\mathcal U_k,&u^k&\in\mathcal U_k.
\end{aligned}
\end{equation}
\end{footnotesize}Since \(u^k\in\mathcal U_k\), chaos decomposition \cite[Thm.~2.6]{janson1997gaussian} and Tonelli's theorem give \(u^k=\sum_{n\ge0}\Pi_nu^k\in \mathcal H_k\).

Deterministic matrix multiplication and time integration preserve chaos orders, as do the associated terminal maps and adjoints. Thus \eqref{ReducedOperators}, \eqref{CouplingOperators}, and \eqref{ChaosCommutation} imply that \(\mathcal A_k\) and \(\mathcal D_{k\ell}\) commute with \(\Pi_n\). \eqref{BaselineTrackingErrors} contain only zeroth and first chaos components, so \(\Pi_n b_k^g=0\) for \(n\ge2\).

Fix \(n\ge2\) and write \(u^{k,*(n)}=\Pi_nu^{k,*}\) and \(x_k=\|u^{k,*(n)}\|_{\mathcal H_k}\). Projecting \eqref{CoupledEquilibrium} onto this chaos and taking inner products with \(u^{k,*(n)}\), coercivity and the Cauchy--Schwarz inequality give:
\begin{footnotesize}
\begin{equation}
\label{HigherChaosVanishing}
\begin{aligned}
\lambda_0x_0^2&\le d_{0m}x_0x_m,\\
\lambda_mx_m^2&\le d_{m0}x_0x_m+d_{mm}x_m^2.
\end{aligned}
\end{equation}
\end{footnotesize}The first inequality gives \(x_0\le d_{0m}x_m/\lambda_0\). Substitution into the second yields:
\begin{footnotesize}
\[
\left(
\lambda_m-d_{mm}
-\frac{d_{m0}d_{0m}}{\lambda_0}
\right)x_m^2\le0.
\]
\end{footnotesize}The same feedback bound \eqref{SmallGainCondition} makes the coefficient positive. Thus \eqref{HigherChaosVanishing} jointly yields \(x_m=x_0=0\), leaving \(u^{k,*}=\Pi_0u^{k,*}+\Pi_1u^{k,*}\).

Since \(u^{k,*}\in\mathcal U_k\), its first chaos component \((\Pi_1u^{k,*})_t\) is \(\mathcal G_t^k\)-measurable and jointly Gaussian with \(Y_t^k\). For a.e. \(t\), Gaussian projection \cite[Thms.~9.1 and~9.8]{janson1997gaussian} gives \(u_t^{k,*}-\mathbb E[u_t^{k,*}]=L(Y_t^k-\mathbb E[Y_t^k])\) for a deterministic matrix \(L=L(k,t)\). The centered observation lies in \(\operatorname{Ran}\operatorname{Cov}(Y_t^k)\) almost surely, and \(\operatorname{Cov}(u_t^{k,*},Y_t^k)=L\operatorname{Cov}(Y_t^k)\). Thus \eqref{AffineEquilibrium} holds with
\begin{footnotesize}
\begin{equation}
\label{AffineCoefficients}
\begin{aligned}
a_k(t)&=\mathbb E[u_t^{k,*}],\\
K_k(t)&=\operatorname{Cov}(u_t^{k,*},Y_t^k)
\operatorname{Cov}(Y_t^k)^\dagger.
\end{aligned}
\end{equation}
\end{footnotesize}Here \(\dagger\) denotes the Moore--Penrose inverse. For \(V\succeq0\), spectral decomposition gives \(V^\dagger=\lim_{n\to\infty}(V^2+n^{-1}I)^{-1}V\). Each approximating map is continuous, so \(V\mapsto V^\dagger\) is Borel measurable. Joint measurability and square integrability give Borel versions of the moments in \eqref{AffineCoefficients}. Hence \(a_k\) and \(K_k\) admit Borel versions, and \eqref{AffineEquilibrium} holds \(dt\otimes\mathbb P\)-almost everywhere.
\end{proof}

\begin{remark}
\label{FeedbackInterpretation}
In \eqref{SmallGainCondition}, \(d_{mm}/\lambda_m\) bounds population consistency feedback with the major control fixed. The term \(d_{0m}d_{m0}/(\lambda_0\lambda_m)\) bounds feedback through the major best response. Thus, \eqref{SmallGainCondition} gives a weighted-norm contraction. Since the operators preserve chaos orders and \(\Pi_n b_k^g=0\) for \(n\ge2\), \eqref{HigherChaosVanishing} applies at each such order. Its first inequality gives \(x_0\le d_{0m}x_m/\lambda_0\). Substituting this into the second yields
\begin{footnotesize}
\[
x_m^2\le
\left(
\frac{d_{mm}}{\lambda_m}
+\frac{d_{0m}d_{m0}}{\lambda_0\lambda_m}
\right)x_m^2.
\]
\end{footnotesize}By \eqref{SmallGainCondition}, the factor is strictly below one, so \(x_m=0\) and then \(x_0=0\). Thus, the same bound eliminates both equilibrium components at every order \(n\ge2\).
\end{remark}

Projection contractivity and \eqref{CouplingOperators} give:
\begin{footnotesize}
\begin{equation}
\label{CouplingNormBounds}
d_{k\ell}\le \bigl(\|\mathcal L_k\|\|Q_k\|_\infty+\|S_k\|_\infty\bigr)\|\mathcal R_{k\ell}\|+ \|\mathcal L_{kT}\|\|Q_{kT}\| \|\mathcal R_{k\ell,T}\|.
\end{equation}
\end{footnotesize}Substituting the bounds in \eqref{CouplingNormBounds} into \eqref{SmallGainCondition}, a verifiable sufficient condition is expressed in terms of the response-operator norms.

\section{$\varepsilon$-Nash Equilibrium of LQG MM WPR MFG with Finite Agents}

In this section, we implement the equilibrium of Theorem~\ref{EquilibriumCharacterization} in LQG MM WPR MFG with finite agents through \(\boldsymbol u^{N,*}=(u^{0,*},u^{1,*},\ldots,u^{N,*})\), where
\begin{footnotesize}
\begin{equation}
\label{CopiedProfile}
u_t^{i,*}=a_m(t)+K_m(t)\bigl(Y_t^i-\mathbb E[Y_t^i]\bigr),\qquad 1\le i\le N.
\end{equation}
\end{footnotesize}Throughout this section, \(\|z\|_2^2=\mathbb E\int_0^T|z_t|^2\,dt\). For \(z\in\mathcal H_k\), this agrees with \(\|z\|_{\mathcal H_k}^2\).

\begin{theorem}
\label{FiniteNashEquilibrium}
Under the conditions of Theorem~\ref{EquilibriumCharacterization}, \(\boldsymbol u^{N,*}\) is an \(\varepsilon_N\)-Nash equilibrium with \(\varepsilon_N\le C N^{-1/2}\):
\begin{footnotesize}
\begin{equation}
\label{FiniteNashInequality}
J_k^N(\boldsymbol u^{N,*})\le J_k^N(v^k,\boldsymbol u^{-k,N,*})+\varepsilon_N
\end{equation}
\end{footnotesize}for every \(N\ge1\), \(k=0,\ldots,N\), and \(v^k\in\mathcal U_k\), where \(\boldsymbol u^{-k,N,*}=(u^{j,*})_{0\le j\le N,\ j\ne k}\). The constant \(C\) is independent of \(N\), \(k\), and \(v^k\).
\end{theorem}

\begin{proof}
Let \(\bar u=P^{\mathcal C}u^{m,*}\), \(\eta_t^N=N^{-1}\sum_{1\le i \le N} u_t^{i,*}-\bar u_t\), and \(\mathcal M_t^N=N^{-1}\sum_{1\le i \le N} \int_0^t\Sigma(s)\,dW_s^i\). By Assumptions~(c)--(d), the tuples \((X_0^i,V_0^i,W^i,B^i)\), \(i\ge1\), are conditionally i.i.d. given \(\chi_0^c\). The family together with \(\chi_0^c\) is independent of \(W^c\). Hence, these tuples remain conditionally i.i.d. given \(\mathcal C_t\). By \eqref{PrivateObservation} and \eqref{CopiedProfile}, the minor controls \(u_t^{i,*}\) are conditionally i.i.d. given \(\mathcal C_t\) for a.e. \(t\), and their conditional mean is \(\bar u_t\). Conditional variance identities, It\^o isometry, and Doob's inequality give:
\begin{footnotesize}
\begin{equation}
\label{FiniteSamplingBounds}
\begin{aligned}
\mathbb E|\bar X_0^N-m_0|^2&=\frac1N\mathbb E|X_0^m-m_0|^2,\\
\mathbb E\int_0^T|\eta_t^N|^2dt&=\frac1N\mathbb E\int_0^T|u_t^{m,*}-\bar u_t|^2dt,\\
\mathbb E\sup_{t\le T}|\mathcal M_t^N|^2&\le\frac4N\int_0^T\|\Sigma(t)\|_{\mathrm F}^2dt.
\end{aligned}
\end{equation}
\end{footnotesize}Here \(\|\cdot\|_{\mathrm F}\) is the Frobenius norm. All three quantities are \(O(N^{-1})\).

Throughout, the finite and limiting systems share the same initial states and Brownian motions. For a major deviation, recompute \((X^0,m)\) with \((v^0,u^{m,*})\); for a minor deviation, retain the equilibrium environment. Set \(e^0=X^{0,N}-X^0\), \(\bar e=\bar X^N-m\), and, for a deviating minor, \(e^i=X^{i,N}-X^{i,v}\), where \(X^{i,v}\) solves \eqref{MFDynamics} using \(v^i,X_0^i,W^i\). Subtracting \eqref{MFDynamics}--\eqref{MFTerm} from \eqref{DynamicsNAgent} and its population average yields:
\begin{footnotesize}
\begin{equation}
\label{FiniteErrorSystem}
\begin{aligned}
d\binom{e_t^0}{\bar e_t}&=\left[\mathbb A(t)\binom{e_t^0}{\bar e_t}+\mathbb B_m(t)(\eta_t^N+\delta_t^N)\right]dt+\binom{0}{d\mathcal M_t^N},\\
de_t^i&=\bigl(A(t)e_t^i+F(t)\bar e_t+G(t)e_t^0\bigr)\,dt.
\end{aligned}
\end{equation}
\end{footnotesize}The initial errors are \(e_0^0=e_0^i=0\) and \(\bar e_0=\bar X_0^N-m_0\). Here \(\delta^N=0\) for a major deviation and \(\delta^N=(v^i-u^{i,*})/N\) for a minor deviation. For \(\|v^i\|_2\le R\), \(\|\delta^N\|_2^2 \le2N^{-2}(R^2+\|u^{m,*}\|_2^2)\). The integral form of \eqref{FiniteErrorSystem} and Gronwall's inequality give:
\begin{footnotesize}
\begin{equation}
\mathbb E\!\sup_{t\le T}(|e_t^0|^2\!+\!|\bar e_t|^2) \!\le \!C\!\Bigl(\! \mathbb E|\!\bar X_0^N\!-\!m_0\!|^2\!+\!\|\eta^N\!\|_2^2\! +\!\|\delta^N\!\|_2^2\! +\!\mathbb E\!\sup_{t\le T}|\!\mathcal M_t^N\!|^2 \!\Bigr).
\end{equation}
\end{footnotesize}The second equation in \eqref{FiniteErrorSystem}, with \(e_0^i=0\), gives \(\mathbb E\sup_{t\le T}|e_t^i|^2 \le C\mathbb E\int_0^T(|e_t^0|^2+|\bar e_t|^2)\,dt\). Combining this bound with \eqref{FiniteSamplingBounds} yields:
\begin{footnotesize}
\begin{equation}
\label{FiniteStateComparison}
\mathbb E\sup_{t\le T} \bigl(|e_t^0|^2+|\bar e_t|^2+|e_t^i|^2\bigr) \le C_R/N,
\end{equation}
\end{footnotesize}with the \(e^i\) term omitted for a major deviation. All constants \(C_R\) are uniform in \(N\), the agent's index, and deviations with \(\|v^k\|_2\le R\).

For \(v_t^i=\psi(t,Y_t^i)\), let \(\widehat v_t^i=\psi(t,Y_t^m)\). By Assumptions~(c)--(d), the replacement preserves the joint law of \((v^i,X_0^i,W^i,X^0,m,\Theta)\). Since the limiting cost and the control \(L^2\) norm remain unchanged, \eqref{MFCost} gives \(J_0^\infty(v^0)=J_0(v^0;u^{m,*})\) and \(J_i^\infty(v^i)=J_m(\widehat v^i;u^{0,*},u^{m,*})\). The differences between the finite and limiting tracking errors satisfy
\begin{footnotesize}
\begin{equation}
\Delta Z^0=e^0-H_0\bar e,\qquad \Delta Z^i=e^i-H_1e^0-H_2\bar e.
\end{equation}
\end{footnotesize}These identities and \eqref{FiniteStateComparison} bound both running and terminal error norms. Under the model assumptions, the states have uniformly bounded second moments for \(\|v\|_2\le R\), with a bound independent of \(v\) and \(N\). For the finite and limiting system, both costs use \(v^k\), so their quadratic control terms cancel. For \(k=0,\ldots,N\), take \(\ell=0\) when \(k=0\) and \(\ell=m\) otherwise. Expanding \eqref{CostFunctional} gives:
\begin{footnotesize}
\begin{equation}
\label{FiniteCostExpansion}
\begin{aligned}
&J_k^N(v^k\!,\!\boldsymbol u^{-k,N,*})\!-\!J_k^\infty(v^k)\!=\!\frac12\mathbb E\int_0^T(2Z_t^{k,N}\!-\!\Delta Z_t^k)^\top Q_\ell(t)\Delta Z_t^k\,dt\\
&+\mathbb E\int_0^T(\Delta Z_t^k)^\top S_\ell(t)v_t^k\,dt+\frac12\mathbb E\!\left[(2Z_T^{k,N}-\Delta Z_T^k)^\top Q_{\ell T}\Delta Z_T^k\right].
\end{aligned}
\end{equation}
\end{footnotesize}By Cauchy--Schwarz, the absolute value of the running terms in \eqref{FiniteCostExpansion} is bounded by \(C(2\|Z^{k,N}\|_2+\|\Delta Z^k\|_2+R)\cdot \|\Delta Z^k\|_2\). The terminal term is estimated similarly. Uniform second-moment bounds and \eqref{FiniteStateComparison} yield:
\begin{footnotesize}
\begin{equation}
\label{FiniteCostComparison}
\begin{aligned}
&\left|J_k^N(v^k,\boldsymbol u^{-k,N,*})-J_k^\infty(v^k)\right|\\
\le &C_R\left(\|\Delta Z^k\|_2^2+\mathbb E|\Delta Z_T^k|^2\right)^{1/2}\le C_RN^{-1/2}.
\end{aligned}
\end{equation}
\end{footnotesize}where \(C_R\) is independent of \(N\), \(k\), and the deviation within this control ball.

Set \(\underline\lambda=\min(\lambda_0,\lambda_m)>0\). By \eqref{Convex},
\begin{footnotesize}
\begin{equation}
\label{FiniteCostCoercivity}
J_k^N(v^k,\boldsymbol u^{-k,N,*}) \ge\frac{\underline\lambda}{2}\|v^k\|_2^2.
\end{equation}
\end{footnotesize}Under the strategy profile \(\boldsymbol u^{N,*}\), Jensen’s inequality bounds \(\left\|\frac{1}{N}\sum_{i=1}^{N}u^{i,*}\right\|_2^2\) by \(\|u^{m,*}\|_2^2\). Linear state estimates and the bounded cost weights then give:
\begin{footnotesize}
\begin{equation}
C_*:=\sup_{N\ge1}\max_{0\le k\le N} J_k^N(\boldsymbol u^{N,*}) \le C(1+U_*^2)<\infty,
\end{equation}
\end{footnotesize}where \(U_*^2=\|u^{0,*}\|_2^2+\|u^{m,*}\|_2^2\). Choose \(R^2>2(C_*+1)/\underline\lambda\). Then \eqref{FiniteCostCoercivity} gives \(\|u^{k,*}\|_2^2 \le2C_*/\underline\lambda<R^2\), while deviations outside this ball cost more than \(C_*+1\). For deviations inside it, \eqref{FiniteCostComparison} and limiting optimality give:
\begin{footnotesize}
\begin{equation}
\label{FiniteNashComparisonChain}
\begin{aligned}
J_k^N(\boldsymbol u^{N,*}) &\le J_k^\infty(u^{k,*})+C_RN^{-1/2}\le J_k^\infty(v^k)+C_RN^{-1/2}\\
&\le J_k^N(v^k,\boldsymbol u^{-k,N,*})+2C_RN^{-1/2}.
\end{aligned}
\end{equation}
\end{footnotesize}Taking \(\varepsilon_N=2C_RN^{-1/2}\) proves \eqref{FiniteNashInequality}.
\end{proof}

\section{NUMERICAL EXPERIMENTS}

In this section, we extend the interbank models in \cite{carmona2015systemic,chang2025largebanks} to WPR with exogenous private observations. The major and minor agents represent large and small banks. States are log reserves, controls are borrowing (positive) or lending (negative) rates, and $\Theta$ represents external liquidity.

Set $T=1$ and choose the parameters in \eqref{DynamicsNAgent}--\eqref{CostFunctional} as:
\begin{footnotesize}
\begin{equation}
\label{NumericalParameters}
\begin{aligned}
&A_0=-0.6,\quad A=-1,\quad B_0=B=0.65,\\
&F_0=G=0.35\gamma,\quad F=b_0=b=0,\quad E_0=E=0.6,\\
&\Sigma_0=0.15,\quad\Sigma=0.08,\quad H_0=H_1=0.4,\\
&H_2=0.25,\quad r_0=0.2,\quad r=0.1,\\
&Q_0=Q_m=1,\quad R_0=R_m=0.15,\\
&Q_{0T}=Q_{mT}=0.2,\quad S_0=S_m=0.
\end{aligned}
\end{equation}
\end{footnotesize}Here $\gamma\ge0$ scales the drift interaction: $F_0$ couples the minor mean to the major agent, and $G$ couples the major to each minor agent. We compare $\gamma=0,1,2$, keeping other parameters fixed, to assess this interaction. The baseline is $\gamma=1$; $\gamma=0$ removes these drift couplings but retains cost coupling.

The common factor and private observations satisfy
\begin{footnotesize}
\begin{equation}
\label{NumericalSignals}
\begin{aligned}
d\Theta_t&=-0.7\Theta_t\,dt+0.3\,dW_t^\theta,\\
dV_t^k&=-V_t^k\,dt+0.4\,dB_t^k,\quad Y_t^k=\Theta_t+0.6V_t^k.
\end{aligned}
\end{equation}
\end{footnotesize}Take $X_0^0=m_0=1$, $X_0^i\sim\mathcal N(1,0.1^2)$, $\Theta_0\sim\mathcal N(0,0.1^2)$, and $V_0^k\sim\mathcal N(0,0.2^2)$, with mutually independent initial variables and Brownian motions.

We discretize \eqref{CoupledEquilibrium} on $96$ uniform Euler steps and evaluate Gaussian moments exactly. At $\gamma=1$, we plot the trajectories for $N=100$. For each $N=25,50,100,200,400,800$, we use $1000$ independent repetitions to estimate:
\begin{footnotesize}
\begin{equation}
\label{NumericalStateError}
\mathcal E_N=\mathbb E\max_{0\le j\le96}\left( |X_{t_j}^{0,N}-X_{t_j}^0|^2 +|\bar X_{t_j}^N-m_{t_j}|^2\right),\quad t_j=j/96.
\end{equation}
\end{footnotesize}The finite and limiting systems share common initial variables and Brownian motions within each repetition.

\begin{figure}[!htbp]
    \centering
    \includegraphics[width=0.94\columnwidth]
        {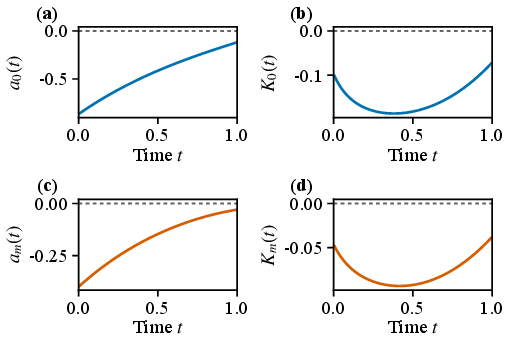}
    \caption{Affine coefficients in \eqref{AffineEquilibrium}
        at $\gamma=1$.}
    \label{NumericalPolicies}
\end{figure}
\begin{figure}[!htbp]
    \centering
    \includegraphics[width=0.94\columnwidth]
        {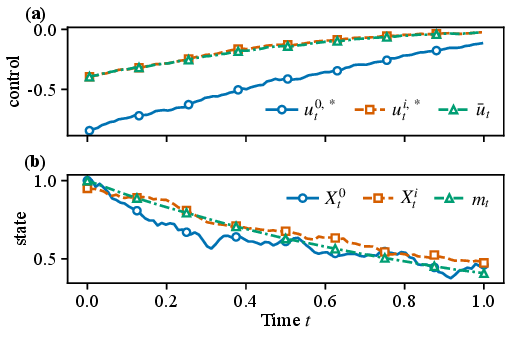}
    \caption{One realization of the limiting controls and states
        at $\gamma=1$.}
    \label{NumericalSamplePaths}
\end{figure}
\begin{figure}[!htbp]
    \centering
    \includegraphics[width=0.94\columnwidth]
        {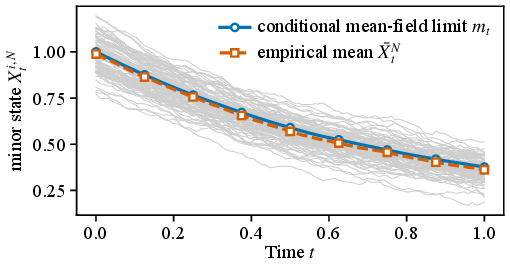}
    \caption{Minor states, their empirical mean, and $m$
        for $N=100$, $\gamma=1$.}
    \label{NumericalMinorTrajectories}
\end{figure}
\begin{figure}[!htbp]
    \centering
    \includegraphics[width=0.98\columnwidth]
        {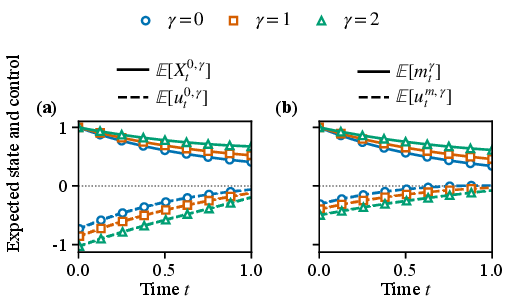}
    \caption{Expected states (solid) and controls (dashed)
        for $\gamma=0,1,2$.}
    \label{NumericalCouplingErrors}
\end{figure}
\begin{figure}[!htbp]
    \centering
    \includegraphics[width=0.94\columnwidth]
        {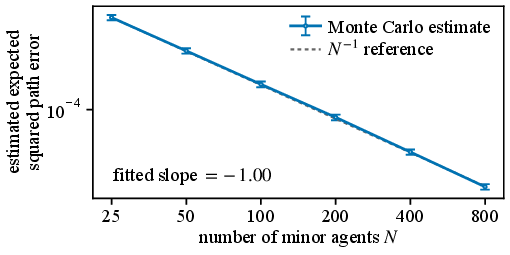}
    \caption{Combined squared state error
        \eqref{NumericalStateError}.
        Error bars: $95\%$ confidence intervals;
        reference slope: $-1$.}
    \label{NumericalTotalError}
\end{figure}
\begin{figure}[!htbp]
    \centering
    \includegraphics[width=0.98\columnwidth]
        {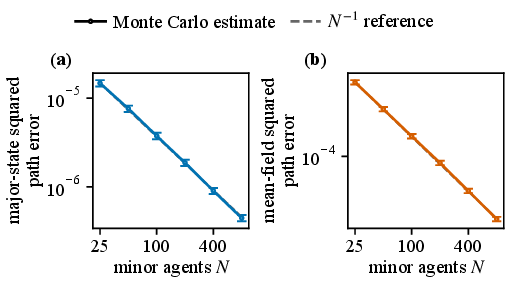}
    \caption{Major state and empirical mean errors.
        Error bars: $95\%$ confidence intervals;
        reference slopes: $-1$.}
    \label{NumericalErrorComponents}
\end{figure}

For $\gamma=0,1,2$, \eqref{CouplingNormBounds} bounds the expression in \eqref{SmallGainCondition} by $0.4815$, $0.4394$, and $0.4257$, respectively, with $\lambda_0=\lambda_m=0.15$. Thus Theorem~\ref{EquilibriumCharacterization} applies.

At \(\gamma=1\), using the assembled matrices and coefficient vectors for \eqref{CoupledEquilibrium}, we obtain
\begin{footnotesize}
\begin{equation}
\label{NumericalOptimalityResidual}
\begin{aligned}
&\frac{\left\|
\begin{pmatrix}
\mathcal A_0u^{0,*}+\mathcal D_{0m}u^{m,*}+b_0^g\\
\mathcal A_mu^{m,*}+\mathcal D_{m0}u^{0,*}+\mathcal D_{mm}u^{m,*}+b_m^g
\end{pmatrix}
\right\|_{\ell^2}}{\max\left\{1,\left(\|b_0^g\|_{\ell^2}^2+\|b_m^g\|_{\ell^2}^2\right)^{1/2}\right\}}\simeq 7.11\times10^{-18}.
\end{aligned}
\end{equation}
\end{footnotesize}For the discrete states, the error of \eqref{MFConsistency} is
\begin{footnotesize}
\begin{equation}
\label{NumericalClosureError}
\max_{0\le j\le96} \left\| \mathbb E\!\left[ X_{t_j}^{u^{m,*}}\mid\mathcal C_{t_j} \right]-m_{t_j} \right\|_{\mathrm{coef},\infty} \simeq 1.11\times10^{-16},
\end{equation}
\end{footnotesize}where, for \(z=c_0+\sum_{\ell=1}^{d}c_\ell\xi_\ell\) in the Gaussian basis used in the discretization, $\|z\|_{\mathrm{coef},\infty}:=\max_{0\le\ell\le d}|c_\ell|,\xi_\ell\overset{\mathrm{i.i.d.}}{\sim}\mathcal N(0,1)$.

Fig.~\ref{NumericalPolicies} shows that \(K_0(t)\) and \(K_m(t)\) are negative. At a fixed time, a higher private signal therefore leads to a lower control value, corresponding to less borrowing or more lending. Figures~\ref{NumericalSamplePaths}--\ref{NumericalMinorTrajectories} show dispersed individual states whose empirical mean tracks $m$. In Fig.~\ref{NumericalCouplingErrors}, stronger coupling produces higher expected log reserves and lower expected controls. The shift toward lending partly offsets the added positive drift.

The fit in Fig.~\ref{NumericalTotalError} gives a slope of \(-1.0014\), which indicates an approximately \(N^{-1}\) decay of \(\mathcal E_N\). Fig.~\ref{NumericalErrorComponents} shows similar decay for both components, and the empirical mean error is larger than the major state error. These results are consistent with the squared-state error bound in \eqref{FiniteStateComparison}, which is a key estimate in the proof of Theorem~\ref{FiniteNashEquilibrium}.

\section{CONCLUSIONS}

This paper studied finite-horizon LQG MM WPR MFGs with exogenous Gaussian private observations. We retain the effects of past controls through affine state representations. Substituting these into the costs and projecting the first-order conditions onto the WPR spaces give individual optimality equations. Mean field consistency then identifies the representative minor agent's best response with the population strategy, completing the coupled system.

Under the model assumptions, coercivity gives unique individual best responses by the Lax--Milgram theorem. The block small-gain condition bounds population consistency feedback and feedback through the major best response, making the equilibrium map contractive in a weighted norm. Banach's fixed point theorem then gives a unique equilibrium over all square-integrable admissible WPR strategies. Since the operators preserve Gaussian chaos orders, the contraction estimate leaves only constant and first-order equilibrium components. The resulting strategies are affine in current private observations.

For the finite system, conditional independence and stability yield \(O(N^{-1})\) squared-state errors. The Cauchy--Schwarz inequality converts these into \(O(N^{-1/2})\) cost differences. Together with limiting optimality, these estimates establish an \(\varepsilon_N\)-Nash equilibrium for one major and \(N\) minor agents, with \(\varepsilon_N=O(N^{-1/2})\). Interbank simulations illustrate coupling effects and state error decay consistent with the theoretical bound.

\addtolength{\textheight}{-12cm}   % This command serves to balance the column lengths
                                  % on the last page of the document manually. It shortens
                                  % the textheight of the last page by a suitable amount.
                                  % This command does not take effect until the next page
                                  % so it should come on the page before the last. Make
                                  % sure that you do not shorten the textheight too much.

%%%%%%%%%%%%%%%%%%%%%%%%%%%%%%%%%%%%%%%%%%%%%%%%%%%%%%%%%%%%%%%%%%%%%%%%%%%%%%%%

%%%%%%%%%%%%%%%%%%%%%%%%%%%%%%%%%%%%%%%%%%%%%%%%%%%%%%%%%%%%%%%%%%%%%%%%%%%%%%%%

%%%%%%%%%%%%%%%%%%%%%%%%%%%%%%%%%%%%%%%%%%%%%%%%%%%%%%%%%%%%%%%%%%%%%%%%%%%%%%%%

\section*{ACKNOWLEDGMENT}

This work was supported by the National Natural Science Foundation of China (NSFC Grant No. 12441101 and 12601852), and the Research Funding of Hangzhou International Innovation Institute of Beihang University (Grant No.2024KQ161).

\bibliographystyle{IEEEtran}
\bibliography{reference}

@article{lasry2006jeux1,
  title={Jeux {\`a} champ moyen. i--le cas stationnaire},
  author={Lasry, Jean-Michel and Lions, Pierre-Louis},
  journal={Comptes Rendus. Math{\'e}matique},
  volume={343},
  number={9},
  pages={619-625},
  year={2006}
}

@article{lasry2006jeux2,
  title={Jeux {\`a} champ moyen. II--Horizon fini et contr{\^o}le optimal},
  author={Lasry, Jean-Michel and Lions, Pierre-Louis},
  journal={Comptes Rendus. Math{\'e}matique},
  volume={343},
  number={10},
  pages={679-684},
  year={2006}
}

@article{huang2006large,
  title={Large population stochastic dynamic games: closed-loop {McKean-Vlasov} systems and the {Nash} certainty equivalence principle},
  author={Huang, Minyi and Malham{\'e}, Roland P and Caines, Peter E},
  journal = {Communications in Information and Systems},
  volume  = {6},
  number  = {3},
  pages   = {221-252},
  year={2006}
}

@article{huang2010major,
    title = {Large-Population {LQG} Games Involving a Major Player: The {Nash} Certainty Equivalence Principle},
    author = {Huang, Minyi},
    journal = {SIAM Journal on Control and Optimization},
    volume = {48},
    number = {5},
    pages = {3318-3353},
    year = {2010}
}

@INPROCEEDINGS{zhang2025nonlinear,
  author={Zhang, Xuanping and Ren, Lu and Yao, Wang and Zhang, Xiao},
  booktitle={2025 IEEE 64th Conference on Decision and Control (CDC)}, 
  title={Nonlinear Mean Field Games with Multiple Major Agents and Multiple Populations of Minor Agents}, 
  year={2025},
  volume={},
  number={},
  pages={6330-6337}
}

@article{sen2016mean,
  author  = {\c{S}en, Nevroz and Caines, Peter E.},
  title   = {Mean Field Game Theory with a Partially Observed Major Agent},
  journal = {SIAM Journal on Control and Optimization},
  volume  = {54},
  number  = {6},
  pages   = {3174-3224},
  year    = {2016}
}

@article{firoozi2021partial,
  author={Firoozi, Dena and Caines, Peter E.},
  journal={IEEE Transactions on Automatic Control}, 
  title={$\epsilon$-Nash Equilibria for Major–Minor LQG Mean Field Games With Partial Observations of All Agents}, 
  year={2021},
  volume={66},
  number={6},
  pages={2778-2786}
}

@inproceedings{charalambous2025decentralized,
  title={Decentralized Optimality Conditions for Non-Cooperative Stochastic Differential Games without Perfect Recall of Information Structures},
  author={Charalambous, Charalambos D},
  booktitle={2025 IEEE 64th Conference on Decision and Control (CDC)},
  year={2025},
  volume={},
  number={},
  pages={1279-1285}
}

@misc{zhang2026partially,
      title={Partially Observed Mean Field Games Without Perfect Recall: Optimality Conditions and Equilibria}, 
      author={Xuanping Zhang and Xiao Zhang and Wang Yao},
      year={2026},
      eprint={2609.00880},
      archivePrefix={arXiv},
      primaryClass={math.OC},
      url={https://arxiv.org/abs/2609.00880}, 
}

@article{witsenhausen1968counterexample,
  author  = {Witsenhausen, H. S.},
  title   = {A Counterexample in Stochastic Optimum Control},
  journal = {SIAM Journal on Control},
  volume  = {6},
  number  = {1},
  pages   = {131-147},
  year    = {1968}
}

@book{janson1997gaussian,
  place={Cambridge},
  series={Cambridge Tracts in Mathematics},
  title={Gaussian Hilbert Spaces},
  publisher={Cambridge University Press},
  author={Janson, Svante}, year={1997},
  collection={Cambridge Tracts in Mathematics}
}

@article{carmona2015systemic,
  author  = {Carmona, Ren{\'e} and Fouque, Jean-Pierre
  and Sun, Li-Hsien},
  title   = {Mean Field Games and Systemic Risk},
  journal = {Communications in Mathematical Sciences},
  volume  = {13},
  number  = {4},
  pages   = {911-933},
  year    = {2015}
}

@article{chang2025largebanks,
  author  = {Chang, Yuanyuan and Firoozi, Dena
  and Benatia, David},
  title = {Large Banks and Systemic Risk: Insights from a Mean-Field Game Model},
  publisher = {Journal of Systems Science & Complexity},
  year = {2025},
  journal = {Journal of Systems Science and Complexity},
  volume = {38},
  number = {1},
  eid = {460},
  pages = {460-494}
}

\end{document}